\documentclass[10pt,twoside]{siamart1116}

\usepackage[english]{babel}
\usepackage{graphicx,epstopdf,epsfig}
\usepackage{amsfonts,epsfig,fancyhdr,graphics, hyperref,amsmath,amssymb}
\usepackage{tikz}

\newcommand{\Names}{Mahyar Mirbabaei}
\newcommand{\Title}{About Conjectures on Graph Eigenvalues after Edge Subdivisions}

\renewcommand{\theequation}{\thesection.\arabic{equation}}
\renewtheorem{theorem}{Theorem}[section]

\begin{document}

\bibliographystyle{plain}

\setcounter{page}{1}

\thispagestyle{empty}

 \title{\Title}

\author{
Mahyar Mirbabaei\thanks{
Sharif University of Technology, Tehran, Iran
(mirbabaei.m@ut.ac.ir).}
}

\markboth{\Names}{\Title}

\maketitle

\begin{abstract}
Let $G$ be a finite simple graph and fix distinct edges $e_1,\dots,e_k$ of $G$. Subdivide each $e_i$ by inserting $n_i$ vertices. We prove that the number of adjacency eigenvalues strictly below $-2$, counted with multiplicity, is constant once all $n_i$ are sufficiently large. The subdivision numbers need not be equal. We also prove that the same constant is obtained if each selected edge is deleted and a sufficiently long pendant path is attached at each of its two ends. These results imply two conjectures of Kumar, Mohar, Pragada, and Zhan.
\end{abstract}



\section{Introduction}\label{sec:intro}

Hoffman and Smith \cite{hoffman-smith} studied how subdividing a single edge changes the spectral radius of a graph. Their subdivision theorem distinguishes edges on internal paths from edges on pendant paths. A related question is how the other adjacency eigenvalues behave when several edges are subdivided repeatedly.

Kumar, Mohar, Pragada, and Zhan \cite{kumar2023subdivisiongrapheigenvalues} considered a graph $G$ with a fixed set of selected edges. They compared two constructions. In the first, each selected edge is replaced by a long path. In the second, the edge is deleted and a pendant path is attached at each of its ends. For each fixed $k$, they proved that the $k$th largest eigenvalues of the two graph sequences have the same limit, and likewise for the $k$th smallest eigenvalues. When all edges are subdivided, they determined these limits in terms of the degree sequence of $G$.

Equality of the limits does not settle the corresponding question about counts: two eigenvalues can both tend to $-2$ while remaining on opposite sides of it. Kumar, Mohar, Pragada, and Zhan proved eventual stabilization of the number of eigenvalues above $2$ and posed two conjectures about the number strictly below $-2$. The first asks whether this count is eventually constant under subdivision. The second compares it with the count for the pendant paths. We prove both statements with the path lengths allowed to vary independently.

Section~\ref{sec:notation} defines the two graph constructions and fixes notation for their characteristic polynomials. Section~\ref{sec:problem} states the two conjectures in the independent-length form proved here. Section~\ref{sec:referenced} collects the results from spectral graph theory, matrix analysis, and calculus that we use. Section~\ref{sec:bridge} uses the bipartite double cover to obtain stabilization for each fixed choice of parities and reduces the remaining comparisons to one edge. Section~\ref{sec:recursions} derives and solves the recurrences for the characteristic polynomials in that case. Section~\ref{sec:master} identifies the terms that determine the sign near $-2$. Section~\ref{sec:signchange} compares the signs for the two constructions and completes the proofs.

\section{Notation}\label{sec:notation}
First of all we denote the kth derivative of a function as $f^{(k)}$, to distinguish with raising a function to the kth power k is wrapped in parenthesis.
Let $G$ be a graph, and let $E'=\{e_1,\dots,e_k\}\subseteq E(G)$ be an ordered set of edges. For nonnegative integers $n_1,\dots,n_k$, we denote by
\[
G(n_1,\dots,n_k)
\]
the graph obtained from $G$ by subdividing the edge $e_i$ exactly $n_i$ times, for each $i=1,\dots,k$. Thus the edge $e_i$ is replaced by a path with $n_i+1$ edges.

If, in addition, each edge $e_i=uv$ in $E'$ is equipped with a fixed orientation from $u$ to $v$, then for nonnegative integers
\[
n_1,n_1',\dots,n_k,n_k'
\]
we write
\[
G\bigl((n_1,n_1'),\dots,(n_k,n_k')\bigr)
\]
for the graph obtained from $G$ by deleting each edge $e_i=uv$ and attaching to $u$ and $v$ two pendant paths of lengths $n_i$ and $n_i'$, respectively.

When a single edge $e$ of $G$ is fixed, we use the abbreviations
\[
G_n:=G(n)
\qquad\text{and}\qquad
G_{n,n'}:=G\bigl((n,n')\bigr),
\]
where the orientation of $e$ is understood from the context.

We denote by $p(G)$ the characteristic polynomial of the adjacency matrix of $G$. Accordingly, we write
\[
p_n:=p(G_n),
\qquad
p_{n,n'}:=p(G_{n,n'}).
\]
Finally, for an interval $(a,b)\subseteq\mathbb{R}$, we denote by
\[
n_{(a,b)}(G)
\]
the number of eigenvalues of $G$ lying in $(a,b)$, counted with algebraic multiplicity.

\begin{figure}[h]
\centering
\begin{tikzpicture}[scale=1, every node/.style={circle, fill, inner sep=1.6pt}]
\node[label=below:$u$] (u) at (0,0) {};
\node[label=below:$v$] (v) at (5,0) {};
\node (l1) at (-1,0) {};
\node (l2) at (-2,0) {};
\node (r1) at (6,0) {};
\node (r2) at (7,0) {};
\node (r3) at (8,0) {};
\draw (u) -- (l1) -- (l2);
\draw (v) -- (r1) -- (r2) -- (r3);
\node[fill=none] at (-1,0.55) {$n=2$};
\node[fill=none] at (7,0.55) {$n'=3$};
\end{tikzpicture}
\caption{The construction $G_{n,n'}$: the oriented edge $e=uv$ is replaced by two pendant paths, of lengths $n$ and $n'$, attached at $u$ and $v$, respectively.}
\label{fig:pendant-notation}
\end{figure}
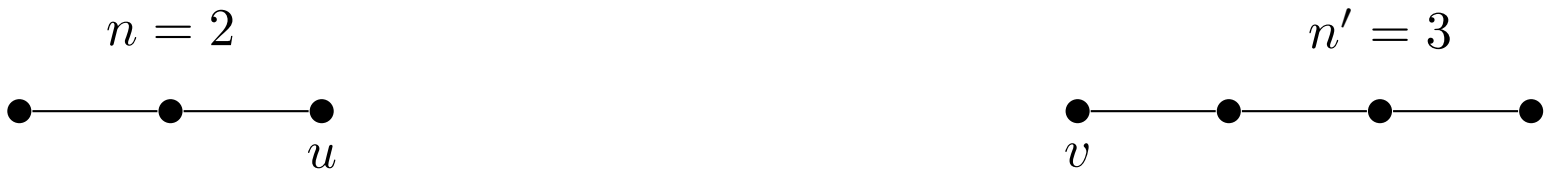

Figures~\ref{fig:subdivision-notation} and~\ref{fig:pendant-notation} illustrate the two graph operations introduced above.

\begin{figure}[h]
\centering
\begin{tikzpicture}[scale=1, every node/.style={circle, fill, inner sep=1.6pt}]
\node[label=below:$u$] (u) at (0,0) {};
\node[label=below:$v$] (v) at (5,0) {};
\node (a1) at (1.2,0) {};
\node (a2) at (2.4,0) {};
\node (a3) at (3.6,0) {};
\draw (u) -- (a1) -- (a2) -- (a3) -- (v);
\node[fill=none] at (2.5,0.55) {$e$ subdivided $3$ times};
\end{tikzpicture}
\caption{The edge $e=uv$ after subdivision. In general, subdividing $e$ exactly $n$ times replaces it with a path of length $n+1$.}
\label{fig:subdivision-notation}
\end{figure}
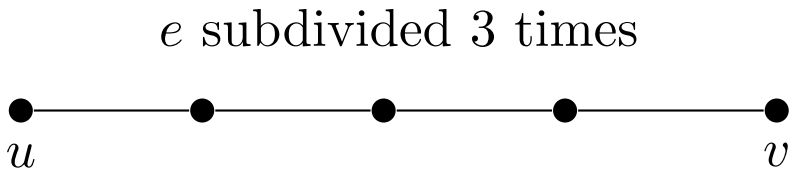

\section{Problem statement}\label{sec:problem}

The following conjectures are stronger versions of the conjectures in \cite{kumar2023subdivisiongrapheigenvalues}. In particular, when all subdivision parameters are taken equal, they reduce to the weaker statements considered there.

\subsection{Conjecture 1}

Let $G$ be a finite graph, and let $E'=(e_1,\dots,e_k)$ be an ordered list of distinct edges of $G$. Then
\[
n_{(-\infty,-2)}\bigl(G(n_1,\dots,n_k)\bigr)
\]
is constant for all sufficiently large integers $n_1,\dots,n_k$, where the threshold depends on $G$ and $E'$.

\subsection{Conjecture 2}

Let $G$ be a finite graph, and let $E'=(e_1,\dots,e_k)$ be an ordered list of directed edges of $G$. Then
\[
n_{(-\infty,-2)}\bigl(G(m_1,\dots,m_k)\bigr)
=
n_{(-\infty,-2)}\bigl(G((n_1,n_1'),(n_2,n_2'),\dots,(n_k,n_k'))\bigr)
\]
for all sufficiently large integers
\[
m_1,\dots,m_k,n_1,\dots,n_k,n_1',\dots,n_k',
\]
where the threshold depends on $G$ and $E'$.

\section{Referenced theorems}\label{sec:referenced}

We collect here several results that will be used in the proof of the main theorem.

\begin{proposition}\label{prop:bound-outside}
Let $G$ be a finite graph, and let $E'=(e_1,\dots,e_k)$ be an ordered list of distinct edges of $G$. Set
\[
Q=\{v\in V(G):\deg_G(v)\ge 3\}.
\]
Then each of the quantities
\[
n_{(-\infty,-2)}\bigl(G(n_1,\dots,n_k)\bigr),\qquad
n_{(2,\infty)}\bigl(G(n_1,\dots,n_k)\bigr),
\]
\[
n_{(-\infty,-2)}\bigl(G((n_1,n_1'),\dots,(n_k,n_k'))\bigr),\qquad
n_{(2,\infty)}\bigl(G((n_1,n_1'),\dots,(n_k,n_k'))\bigr)
\]
is bounded above by $|Q|$.
\end{proposition}

\begin{proof}
This follows from the proof of Proposition~18 in \cite{kumar2023subdivisiongrapheigenvalues}.
\end{proof}

\begin{proposition}\label{prop:positive-stabilization}
Let $G$ be a finite graph, and let $E'=(e_1,\dots,e_k)$ be an ordered list of distinct edges of $G$. Then
\[
n_{(2,\infty)}\bigl(G(n_1,\dots,n_k)\bigr)
\]
is constant for all sufficiently large integers $n_1,\dots,n_k$, where the threshold depends on $G$ and $E'$.
\end{proposition}

\begin{proof}
By Proposition~\ref{prop:bound-outside} and Proposition~17 in
\cite{kumar2023subdivisiongrapheigenvalues}.
\end{proof}

\begin{theorem}\label{thm:schwenk}
Let $G$ be a graph and let $v\in V(G)$. Then
\[
p(G)=\lambda\,p(G-v)-\sum_{u\in N_G(v)}p(G-v-u)-2\sum_{C\in C_v}p(G-C),
\]
where $N_G(v)$ is the neighborhood of $v$ in $G$, and $C_v$ is the set of cycles of $G$ containing $v$.
\end{theorem}

\begin{proof}
This is Theorem~2 of \cite{10.1007/BFb0066438}.
\end{proof}
\begin{theorem}\label{bruno-formula}
The Formula of Faa di Bruno:
\begin{equation}
(f(g(t)))^{(n)} = \sum \frac{n!}{k_1!k_2!...k_n!}f^{(k)}(g(t))(\frac{g^{(1)}(t)}{1!})^{k_1}...(\frac{g^{(n)}(t)}{n!})^{k_n}
\end{equation}
where the sum runs over all $k_i$ such that $k_1+2k_2+3k_3+...+nk_n=n$.
\end{theorem}
\begin{proof}
See Theorem 2 of \cite{roman-bruno formula}.
\end{proof}

\begin{theorem}[Jacobi's Minor Identity for Adjugates\cite{matrix-jacobi-identity}]
\label{thm:jacobi-minor}
Let $B$ be an $n \times n$ matrix with $n \ge 2$, and nonzero determinant. let $\operatorname{adj}(B)$ denote its adjugate matrix. For any distinct indices $u, v \in \{1, \dots, n\}$, let $B(\widehat{uv})$ denote the $(n-2) \times (n-2)$ principal submatrix obtained by deleting both rows and columns $u$ and $v$ from $B$. Then,
\begin{equation}
\label{eq:jacobi-minor}
\operatorname{adj}(B)_{uu} \operatorname{adj}(B)_{vv} - \operatorname{adj}(B)_{uv} \operatorname{adj}(B)_{vu} = \det(B) \cdot \det B(\widehat{uv}).
\end{equation}
In particular, if $B$ is symmetric and we denote $f = \det(B)$, $f_u = \operatorname{adj}(B)_{uu}$, $f_v = \operatorname{adj}(B)_{vv}$, $f_{uv} = \det B(\widehat{uv})$, and $g = \operatorname{adj}(B)_{uv} = \operatorname{adj}(B)_{vu}$, then
\begin{equation}
f_u f_v - g^2 = f f_{uv}.
\end{equation}
\end{theorem}

\begin{proof}
Without loss of generality, by permuting rows and columns if necessary, assume that $u$ and $v$ correspond to the first two indices $\{1, 2\}$. Partition $B$ and its adjugate $\operatorname{adj}(B)$ conformally as block matrices:
\[
B = \begin{pmatrix} B_{11} & B_{12} \\ B_{21} & B_{22} \end{pmatrix}, \qquad
\operatorname{adj}(B) = \begin{pmatrix} A_{11} & A_{12} \\ A_{21} & A_{22} \end{pmatrix},
\]
where $B_{11}, A_{11} \in \mathbb{C}^{2 \times 2}$ correspond to indices $\{u, v\}$, and $B_{22} = B(\widehat{uv}) \in \mathbb{C}^{(n-2) \times (n-2)}$.

Multiplying $B$ by a block matrix containing the first two columns of $\operatorname{adj}(B)$ yields:
\[
\begin{pmatrix} B_{11} & B_{12} \\ B_{21} & B_{22} \end{pmatrix}
\begin{pmatrix} A_{11} & 0 \\ A_{21} & I_{n-2} \end{pmatrix}
=
\begin{pmatrix} B_{11} A_{11} + B_{12} A_{21} & B_{12} \\ B_{21} A_{11} + B_{22} A_{21} & B_{22} \end{pmatrix}.
\]
Since $B \operatorname{adj}(B) = \det(B) I_n$, the block entries on the right-hand side satisfy:
\[
B_{11} A_{11} + B_{12} A_{21} = \det(B) I_2, \qquad \text{and} \qquad B_{21} A_{11} + B_{22} A_{21} = 0.
\]
Hence, the product simplifies to the block upper-triangular matrix:
\[
B \begin{pmatrix} A_{11} & 0 \\ A_{21} & I_{n-2} \end{pmatrix}
=
\begin{pmatrix} \det(B) I_2 & B_{12} \\ 0 & B_{22} \end{pmatrix}.
\]
Taking determinants of both sides and using multiplicativity gives:
\[
\det(B) \det(A_{11}) = \det \begin{pmatrix} \det(B) I_2 & B_{12} \\ 0 & B_{22} \end{pmatrix} = (\det(B))^2 \det(B_{22}).
\]
When $\det(B) \ne 0$, dividing both sides by $\det(B)$ yields:
\[
\det(A_{11}) = \det(B) \det(B_{22}).
\]
Because both sides are polynomial functions in the entries of $B$, the identity holds universally for all matrices over any commutative ring by polynomial density (or continuity over $\mathbb{C}$).

Finally, substituting $\det(A_{11}) = \operatorname{adj}(B)_{uu}\operatorname{adj}(B)_{vv} - \operatorname{adj}(B)_{uv}\operatorname{adj}(B)_{vu}$ and $B_{22} = B(\widehat{uv})$ gives~\eqref{eq:jacobi-minor}. The second part follows immediately from the symmetry of $B$, which implies that $\operatorname{adj}(B)_{vu}=\operatorname{adj}(B)_{uv}=g$.
\end{proof}

\section{The bridge between positive and negative}\label{sec:bridge}

\begin{theorem}\label{thm:positive-stabilization}
Let $G$ be a graph, and let $E'=(e_1,\dots,e_k)$ be an ordered list of distinct edges of $G$.
Assume that
\[
n_i \equiv m_i \pmod 2 \qquad \text{for all } i=1,\dots,k.
\]
Then there exists a constant $C=C(G,E')$ such that whenever
\[
n_i \ge C \quad \text{and} \quad m_i \ge C \qquad \text{for all } i,
\]
we have
\[
n_{(2,\infty)}\!\left(K_2 \otimes G(n_1,\dots,n_k)\right)
=
n_{(2,\infty)}\!\left(K_2 \otimes G(m_1,\dots,m_k)\right).
\]
\end{theorem}

\begin{figure}[ht]
\centering
\begin{minipage}{0.48\textwidth}
\centering
\begin{tikzpicture}[scale=1, every node/.style={font=\small}]
    \draw[gray!50,dashed] (-0.4,1.6) -- (4.4,1.6);
    \draw[gray!50,dashed] (-0.4,0) -- (4.4,0);

    \node[left] at (-0.4,1.6) {$0$-layer};
    \node[left] at (-0.4,0) {$1$-layer};

    \coordinate (u0) at (0,1.6);
    \coordinate (x1) at (1,0);
    \coordinate (x2) at (2,1.6);
    \coordinate (x3) at (3,0);
    \coordinate (v0) at (4,1.6);

    \draw[thick] (u0) -- (x1) -- (x2) -- (x3) -- (v0);

    \fill (u0) circle (1.5pt);
    \fill (x1) circle (1.5pt);
    \fill (x2) circle (1.5pt);
    \fill (x3) circle (1.5pt);
    \fill (v0) circle (1.5pt);

    \node[above] at (u0) {$(0,u)$};
    \node[below] at (x1) {$w_1$};
    \node[above] at (x2) {$w_2$};
    \node[below] at (x3) {$w_3$};
    \node[above] at (v0) {$(0,v)$};

    \node at (2,-0.65) {odd subdivision number};
\end{tikzpicture}
\end{minipage}
\hfill
\begin{minipage}{0.48\textwidth}
\centering
\begin{tikzpicture}[scale=1, every node/.style={font=\small}]
    \draw[gray!50,dashed] (-0.4,1.6) -- (5.4,1.6);
    \draw[gray!50,dashed] (-0.4,0) -- (5.4,0);

    \node[left] at (-0.4,1.6) {$0$-layer};
    \node[left] at (-0.4,0) {$1$-layer};

    \coordinate (u0) at (0,1.6);
    \coordinate (y1) at (1,0);
    \coordinate (y2) at (2,1.6);
    \coordinate (y3) at (3,0);
    \coordinate (y4) at (4,1.6);
    \coordinate (v1) at (5,0);

    \draw[thick] (u0) -- (y1) -- (y2) -- (y3) -- (y4) -- (v1);

    \fill (u0) circle (1.5pt);
    \fill (y1) circle (1.5pt);
    \fill (y2) circle (1.5pt);
    \fill (y3) circle (1.5pt);
    \fill (y4) circle (1.5pt);
    \fill (v1) circle (1.5pt);

    \node[above] at (u0) {$(0,u)$};
    \node[below] at (y1) {$w_1$};
    \node[above] at (y2) {$w_2$};
    \node[below] at (y3) {$w_3$};
    \node[above] at (y4) {$w_4$};
    \node[below] at (v1) {$(1,v)$};

    \node at (2.5,-0.65) {even subdivision number};
\end{tikzpicture}
\end{minipage}
\caption{Parity of the zigzag path in $K_2\otimes G$ associated with a subdivided edge $uv$. Starting from $(0,u)$, the path ends at $(0,v)$ when the subdivision number is odd and at $(1,v)$ when it is even. Hence adding two subdivision vertices preserves the endpoint type.}
\label{fig:zigzag-parity}
\end{figure}
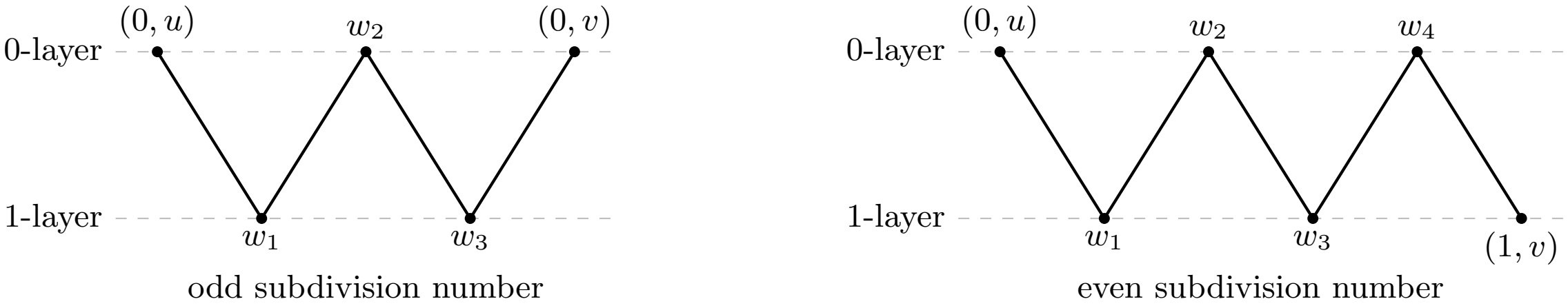

\begin{proof}
It suffices to consider the case $m_i \ge n_i$ for every $i$.
Fix a selected edge $e_i=uv$. In the graph $K_2\otimes G(n_1,\dots,n_k)$, the subdivision of $e_i$ gives rise to a zigzag path beginning at $(0,u)$. Its endpoint is determined solely by the parity of the subdivision length: by Figure~\ref{fig:zigzag-parity}, the path ends at $(0,v)$ when the length is even and at $(1,v)$ when the length is odd. Since
\[
m_i \equiv n_i \pmod 2,
\]
passing from $n_i$ to $m_i$ inserts complete two-step zigzag blocks and does not alter the endpoint type of the corresponding path.

Applying this argument to each edge in $E'$, we see that
$K_2\otimes G(m_1,\dots,m_k)$ is obtained from
$K_2\otimes G(n_1,\dots,n_k)$ by further even subdivision along the chosen zigzag paths. The stabilization result of Proposition~\ref{prop:positive-stabilization} therefore yields
\[
n_{(2,\infty)}\!\left(K_2 \otimes G(n_1,\dots,n_k)\right)
=
n_{(2,\infty)}\!\left(K_2 \otimes G(m_1,\dots,m_k)\right),
\]
as required.
\end{proof}

\begin{theorem}\label{thm:negative-stabilization}
Let $G$ be a graph, and let $E'=(e_1,\dots,e_k)$ be an ordered list of distinct edges of $G$.
Assume that
\[
n_i \equiv m_i \pmod 2 \qquad \text{for all } i=1,\dots,k.
\]
Then there exists a constant $C=C(G,E')$ such that whenever
\[
n_i \ge C \quad \text{and} \quad m_i \ge C \qquad \text{for all } i,
\]
we have
\[
n_{(-\infty,-2)}\!\left(G(n_1,\dots,n_k)\right)
=
n_{(-\infty,-2)}\!\left(G(m_1,\dots,m_k)\right).
\]
\end{theorem}

\begin{proof}
By the identity
\[
n_{(-\infty,-2)}\!\left(G(n_1,\dots,n_k)\right)
+
n_{(2,\infty)}\!\left(G(n_1,\dots,n_k)\right)
=
n_{(2,\infty)}\!\left(K_2 \otimes G(n_1,\dots,n_k)\right),
\]
the result follows from Theorem~\ref{thm:positive-stabilization} together with the stabilization result of Proposition~\ref{prop:positive-stabilization}.

\end{proof}

\begin{theorem}\label{thm:pendant-stabilization}
Let $G$ be a graph, and let $E'=(e_1,\dots,e_k)$ be an ordered list of directed edges of $G$.
Then there exists a constant $C=C(G,E')$ such that if
\[
n_i \ge C \quad \text{and} \quad n_i' \ge C \qquad \text{for all } i,
\]
then both
\[
n_{(-\infty,-2)}\!\left(G\big((n_1,n_1'),(n_2,n_2'),\dots,(n_k,n_k')\big)\right)
\quad \text{and} \quad
n_{(2,\infty)}\!\left(G\big((n_1,n_1'),(n_2,n_2'),\dots,(n_k,n_k')\big)\right)
\]
are constant.
\end{theorem}

\begin{proof}
If $m_i \ge n_i$ and $m_i' \ge n_i'$ for all $i$, then
\[
G\big((n_1,n_1'),\dots,(n_k,n_k')\big)
\]
is a subgraph of
\[
G\big((m_1,m_1'),\dots,(m_k,m_k')\big).
\]
Therefore, by the interlacing theorem,
\[
n_{(2,\infty)}\!\left(G\big((n_1,n_1'),\dots,(n_k,n_k')\big)\right)
\le
n_{(2,\infty)}\!\left(G\big((m_1,m_1'),\dots,(m_k,m_k')\big)\right)
\]
and
\[
n_{(-\infty,-2)}\!\left(G\big((n_1,n_1'),\dots,(n_k,n_k')\big)\right)
\le
n_{(-\infty,-2)}\!\left(G\big((m_1,m_1'),\dots,(m_k,m_k')\big)\right).
\]
Since these counts are bounded above from Proposition~\ref{prop:bound-outside} and are monotone under subdivision, they must eventually stabilize.
\end{proof}

\subsection*{The one edge case}
\begin{theorem}\label{sandwitch}
For large k,m,n such that k+m = 2n we have:\\
$0\leq n_{(-\infty,-2)}(G_{2n+1})-n_{(-\infty,-2)}(G_{k,m})\leq1$ and $ 0\leq n_{(-\infty,-2)}(G_{2n+2})-n_{(-\infty,-2)}(G_{k+1,m})\leq1$\\and
 $ |n_{(-\infty,-2)}(G_{2n+1})-n_{(-\infty,-2)}(G_{2n+2})|\leq1$.
\end{theorem}
\begin{proof}
The first one is true because $G_{k,m}$ is a subgraph of $G_{2n+1}$ where only one vertex is missing hence by interlacing the difference can only be one.\\
The second one has the same proof and the third one follows from Theorem~\ref{thm:pendant-stabilization} and the first two inequalities.
\end{proof}
\begin{theorem}{The sign criterion}\label{sign-criterion}
If for every graph G and sufficiently large n,k,m such that k+m=2n+1 there is a small enough epsilon such that for $x \in (-2-\epsilon,-2)$, $p_{k,m}$ and $p_{2n+1}$ have the same signs then conjecture 2 holds for the single edge case.
\end{theorem}
\begin{proof}
Taking k,m large enough we can assume that $n_{(-\infty,-2)}(G_{k,m}) = n_{(-\infty,-2)}(G_{k-1,m})$ by Theorem~\ref{thm:pendant-stabilization}, so using Theorem~\ref{sandwitch} we see that the difference between $n_{(-\infty,-2)}(G_{k,m})$ and $n_{(-\infty,-2)}(G_{2n+1})$ is at most one so if they have the same parity they will be equal.\\
Now notice that taking $\epsilon$ small enough so that $p_{k,m}$ and $p_{2n+1}$ are nonzero in $(-2-\epsilon,-2)$; the parity of the corresponding eigenvalues(roots) will be determined by the sign of $p_{k,m}(x)$ and $p_{2n+1}(x)$ for x in $(-2-\epsilon,-2)$.
The last step remaining is the fact that the same thing will hold for $p_{2n}$. There is a trick here, we can replace the main graph G with $G_1$ and then $p_{2n}(G)$ will be $p_{2n-1}(G_1)$ and since the previous statement works for all graphs the proof is done.
\end{proof}

\begin{theorem}\label{from all to one}
Suppose Conjecture 2 holds for every graph with a single marked edge.
Let $G$ be a finite simple graph and let $E'=(e_1,\ldots,e_k)$ be an
ordered list of distinct edges of $G$, with an orientation fixed for each edge.
Then there exists $C=C(G,E')$ such that
\[
n_{(-\infty,-2)}\!\left(G(n_1,\ldots,n_k)\right)
= n_{(-\infty,-2)}\!\left(G\big((m_1,m_1'),\ldots,(m_k,m_k')\big)\right)
\]
whenever $n_i,m_i,m_i'\ge C$ for every $i=1,\ldots,k$.
\end{theorem}
\begin{proof}
For each marked edge, consider either a subdivision or a pair of pendant
paths, and fix the parities of the corresponding lengths. By
Theorem~\ref{thm:negative-stabilization}, the count stabilizes within
each such class. This also holds for the mixed classes, since a pendant
path can itself be obtained by subdividing a pendant edge. As there
are only finitely many classes, we may take $C$ large enough that all
of them have stabilized.

Now consider two classes that agree at every edge except $e_r$, where
one has a subdivision and the other has a pair of pendant paths. Fix
the same lengths, all at least $C$, at the other edges. Applying the
one-edge case to $e_r$ in this common background graph gives equality
for sufficiently large lengths at $e_r$ of the prescribed parities.
Since both classes have already stabilized, this one equality shows
that the counts are equal throughout the two classes.

Fix any subdivision class and any pendant class. They can be joined
by a sequence of classes in which consecutive classes differ at only
one edge: take the pendant pairs with their prescribed parities at
the first $i$ edges and the subdivisions with their prescribed
parities at the remaining edges, for $i=0,\ldots,k$. By the preceding
argument all these classes have the same count, proving Conjecture 2.
\end{proof}
With this result we will focus on the single edge case for the rest of the paper.

\section{The recursion formulas and their solution}\label{sec:recursions}
From here on we shall fix c(x) for our graph G with edge e defined as:
let Q be the set of all cycles that include e, $c(x) =  2\sum_{q \in Q}p(G-q)$.
\begin{lemma}\label{recur-formula}
For G agraph and e a fixed edge:
\[p_{2n+1} = xp_{n,n}-p_{n,n-1}-p_{n-1,n}-c(x)\]
\[p_{2n} = xp_{n,n-1}-p_{n-1,n-1}-p_{n,n-2}-c(x)\]
\end{lemma}
\begin{proof}
apply Theorem~\ref{thm:schwenk} to the vertex in the middle of the subdivision path.
\end{proof}
\begin{lemma}\label{pendant recur-formula}
\[p_{n,m} = xp_{n,m-1}-p_{n,m-2}\]
\[p_{n,m} = xp_{n-1,m}-p_{n-2,m}\]
\end{lemma}
\begin{proof}
apply Theorem~\ref{thm:schwenk} to the pendant vertex.
\end{proof}
\begin{theorem}\label{recur-sol cosine}
For $x \in (-2,0)$ using change of coordinates $x = -2cos(t)$:
\[p_{n,m+1} = (-1)^m(\frac{sin((m+1)t)}{sin(t)}p_{n,1}+\frac{sin(mt)}{sin(t)}p_{n,0})\]
\[p_{n+1,m} = (-1)^n(\frac{sin((n+1)t)}{sin(t)}p_{1,m}+\frac{sin(nt)}{sin(t)}p_{0,m})\]
\end{theorem}
\begin{proof}
It suffices to prove the first one since the second one is basically the same thing.\\
Using lemma~\ref{pendant recur-formula} we can write our solution in matrix format:
\[
\begin{bmatrix}
x  & -1\\
1 &  0
\end{bmatrix}^m
\begin{bmatrix}
p_{n,1}\\
p_{n,0}
\end{bmatrix}
=
\begin{bmatrix}
p_{n,m+1}\\
p_{n,m}
\end{bmatrix}
\]
we can diagonalize under our change of coordinates to solve:
\[
\begin{bmatrix}
x  & -1\\
1 &  0
\end{bmatrix}
=
\begin{bmatrix}
\frac{e^{it}}{e^{it}-e^{-it}}  & -e^{-it}\\
\frac{-1}{e^{it}-e^{-it}} &  1
\end{bmatrix}
\begin{bmatrix}
-e^{it}  & 0\\
0 &  -e^{-it}
\end{bmatrix}
\begin{bmatrix}
1  & e^{-it}\\
\frac{1}{e^{it}-e^{-it}} &  \frac{e^{it}}{e^{it}-e^{-it}}
\end{bmatrix}
\]
calculating the power using this form is straightforward and completes the proof.
\end{proof}
\begin{theorem}\label{recur-sol cosh}
For $x \in (-\infty,-2)$ using change of coordinates $x = -2cosh(t)$:
\[p_{n,m+1} = (-1)^m(\frac{sinh((m+1)t)}{sinh(t)}p_{n,1}+\frac{sinh(mt)}{sinh(t)}p_{n,0})\]
\[p_{n+1,m} = (-1)^n(\frac{sinh((n+1)t)}{sinh(t)}p_{1,m}+\frac{sinh(nt)}{sinh(t)}p_{0,m})\]
\end{theorem}
\begin{proof}
It is completely identical to Theorem~\ref{recur-sol cosine} replacing $e^{it}$ with $e^t$.
\end{proof}
\begin{lemma}\label{recur-sol -2}
\[p_{n,m+1}(-2) = (-1)^m((m+1)p_{n, 1}(-2)+mp_{n,0}(-2))\]
\[p_{n+1,m}(-2) = (-1)^n((n+1)p_{1, m}(-2)+np_{0,m}(-2))\]
\end{lemma}
\begin{proof}
Take the limit.
\end{proof}
\begin{theorem}\label{recur-sol pendant}
For $x \in (-\infty,-2)$ using change of coordinates $x = -2cosh(t)$:
\begin{gather}
p_{n+1,m+1} = (-1)^{m+n}(\frac{sinh((m+1)t)}{sinh(t)}\frac{sinh((n+1)t)}{sinh(t)}p_{1,1}+\frac{sinh((m+1)t)}{sinh(t)}\frac{sinh(nt)}{sinh(t)}p_{0,1}\notag\\+\frac{sinh(mt)}{sinh(t)}\frac{sinh((n+1)t)}{sinh(t)}p_{1,0}+\frac{sinh(mt)}{sinh(t)}\frac{sinh(nt)}{sinh(t)}p_{0,0})
\end{gather}
\end{theorem}
\begin{proof}
Apply Theorem~\ref{recur-sol cosh} twice.
\end{proof}
\begin{theorem}\label{recur-sol}
For $x \in (-2,0)$ using change of coordinates $x = -2cos(t)$:
\[p_{2(n+1)+1} = \frac{-1}{sin(t)}(sin(2(n+1)t)p_{1,1}+sin((2n+1)t)(p_{1,0}+p_{0,1})+sin(2nt)p_{0,0}) - c(-2cos(t))\]
For $x \in (-\infty,-2)$ using change of coordinates $x = -2cosh(t)$:
\[p_{2(n+1)+1} = \frac{-1}{sinh(t)}(sinh(2(n+1)t)p_{1,1}+sinh((2n+1)t)(p_{1,0}+p_{0,1})+sinh(2nt)p_{0,0}) -c(-2cosh(t))\]
For x =-2 or t=0:
\[p_{2(n+1)+1} = -(2(n+1)p_{1,1}+(2n+1)(p_{1,0}+p_{0,1})+2np_{0,0})-c(-2)\]
\end{theorem}
\begin{proof}
using lemma~\ref{recur-formula} and applying Theorem~\ref{recur-sol cosh} twice we get:
\begin{gather}p_{2(n+1)+1}=\notag\\\frac{1}{sinh^2(t)}(-2cosh(t)(sinh^2((n+1)t)p_{1,1}+sinh((n+1)t)sinh(nt)(p_{1,0}+p_{0,1})+sinh^2(nt)p_{0,0})+\notag\\(2sinh((n+1)t)sinh(nt)p_{1,1}+(sinh^2(nt)+sinh((n+1)t)sinh((n-1)t))(p_{1,0}+p_{0,1})+\notag\\2sinh(nt)sinh((n-1)t)p_{0,0})-c(-2cosh(t))\end{gather}
\begin{gather}p_{2(n+1)+1}=\frac{1}{sinh^2(t)}(2sinh((n+1)t)(sinh(nt)-cosh(t)sinh((n+1)t))p_{1,1}+\notag\\(sinh(nt)(sinh(nt)-cosh(t)sinh((n+1)t))+\notag\\sinh((n+1)t)(sinh((n-1)t)-cosh(t)sinh(nt)))(p_{1,0}+p_{0,1})+\notag\\2sinh(nt)(sinh((n-1)t)-cosh(t)sinh(nt))p_{0,0})-c(-2cosh(t))\end{gather}
using $cosh(t)sinh((n+1)t)-sinh(nt)=cosh((n+1)t)sinh(t)$ we simplify the above expression.\\ 
\begin{gather}p_{2(n+1)+1}=\frac{1}{sinh^2(t)}(2sinh((n+1)t)(-cosh((n+1)t)sinh(t))p_{1,1}+\notag\\(sinh(nt)(-cosh((n+1)t)sinh(t))+sinh((n+1)t)(-cosh(nt)sinh(t)))(p_{1,0}+p_{0,1})+\notag\\2sinh(nt)(-cosh(nt)sinh(t))p_{0,0})-c(-2cosh(t))\end{gather}
Here we can obtain the statement of the theorem after using angle sum formulas.\\
This proves the second statement; the first one is proved similarly just replace cosh and sinh with cos and sin and use Theorem~\ref{recur-sol cosine} instead of Theorem~\ref{recur-sol cosh}.\\
The third part is just the limit of the first part.
\end{proof}
These are the master equations that we shall work with to prove the Conjecture.
\begin{theorem}\label{mastereq-even}
For $x \in (-\infty,-2)$ using the change of coordinates $x = -2cosh(t)$:
\[p_{2(n+1)} = \frac{1}{sinh(t)}(sinh((2n+1)t)p_{1,1}+sinh(2nt)(p_{1,0}+p_{0,1})+sinh((2n-1)t)p_{0,0}) -c(-2cosh(t))\]
\end{theorem}
\begin{proof}
The proof is the same as Theorem~\ref{recur-sol} with slightly different parameters.
\end{proof}
The observant reader might notice that we are freely using t on both sides of the equations although these are different changes of coordinates. If done without care this might cause problems at -2; because we are defining the values at that point as a limit so the limit of the derivatives must be investigated.
\begin{lemma}\label{the two sides}
Let p be a given polynomial and make the change of variables x=-2cosh(t) for $x \in (-\infty,-2)$ and the change of variables x=-2cos(t) for $x \in (-2,0)$.
If we define $(p(-2cos(t)))^{(k+)}(0)$ as the limit of the kth derivatives in terms of t approaching -2 from the right and,
$(p(-2cosh(t)))^{(k-)}(0)$ as the limit of the kth derivatives in terms of t approaching -2 from the left(when t goes to zero x goes to -2); then:
\[|(p(-2cos(t)))^{(k+)}(0)| = |p(-2cosh(t)))^{(k-)}(0)|\]
\end{lemma}
\begin{proof}
Notice that the odd derivatives of cosh and cosine are zero in the limit so we are left with evaluating the even ones:
\[(-2cosh(t))^{(2k)}(0)=-2\]
\[(-2cos(t))^{(2k)}(0) = (-1)^k(-2)\]
so substituting into Theorem~\ref{bruno-formula} for cosine we see that:
\begin{equation}
(p(-2cos(t)))^{(2n+)}(0) = \sum \frac{2n!}{k_2!k_4!...k_{2n}!}p^{(k_2+...k_{2n})}(-2)(\frac{-1(-2)}{2!})^{k_2}...(\frac{(-1)^i(-2)}{2i!})^{k_{2i}}...(\frac{(-1)^n(-2)}{2n!})^{k_{2n}}
\end{equation}
Where the sum is over different choices of $k_i$ satisfying $2n = 2k_2+4k_4+...+2nk_{2n}$.(We do not count the odd terms within the formula since they are all zero)
\begin{gather}
|\sum \frac{2n!}{k_2!k_4!...k_{2n}!}p^{(k_2+...k_{2n})}(-2)(\frac{-1(-2)}{2!})^{k_2}...(\frac{(-1)^i(-2)}{2i!})^{k_{2i}}...(\frac{(-1)^n(-2)}{2n!})^{k_{2n}}| =\notag\\ |(-1)^{n}\sum \frac{2n!}{k_2!k_4!...k_{2n}!}p^{(k_2+...k_{2n})}(-2)(\frac{-2}{2!})^{k_2}...(\frac{-2}{2i!})^{k_{2i}}...(\frac{-2}{2n!})^{k_{2n}}|
\end{gather}
\begin{gather}
 |(-1)^{n}\sum \frac{2n!}{k_2!k_4!...k_{2n}!}p^{(k_2+...k_{2n})}(-2)(\frac{-2}{2!})^{k_2}...(\frac{-2}{2i!})^{k_{2i}}...(\frac{-2}{2n!})^{k_{2n}}| =\notag\\  |\sum \frac{2n!}{k_2!k_4!...k_{2n}!}p^{(k_2+...k_{2n})}(-2)(\frac{-2}{2!})^{k_2}...(\frac{-2}{2i!})^{k_{2i}}...(\frac{-2}{2n!})^{k_{2n}}|
\end{gather}
while substituting for cosh gives:
\begin{equation}
|(p(-2cosh(t)))^{(2n-)}(0)| = |\sum \frac{2n!}{k_2!k_4!...k_{2n}!}p^{(k_2+...k_{2n})}(-2)(\frac{-2}{2!})^{k_2}...(\frac{-2}{2i!})^{k_{2i}}...(\frac{-2}{2n!})^{k_{2n}}|
\end{equation}
so they are the same.
\end{proof}
\begin{lemma}\label{poly-sin}
cos(nt) is a polynomial in terms of cos(t) and 
$\frac{sin(nt)}{sin(t)}$ is a polynomialin terms of cos(t).(as a result, these are also polynomials in -2cos(t))
\end{lemma}
\begin{proof}
\[\frac{sin(nt)}{sin(t)} = \frac{e^{int}-e^{-int}}{e^{it}-e^{-it}} = \sum_{j=0}^{n-1}e^{it(n-1-j)}e^{-itj}\]
\[ \sum_{j=0}^{n-1}e^{it(n-1-j)}e^{-itj} =  \sum_{j=0}^{n-1}e^{it(n-1-2j)} = \frac{1}{2}( \sum_{j=0}^{n-1}e^{it(n-1-2j)} +  \sum_{j=0}^{n-1}e^{-it(n-1-2j)})\]
\[\frac{1}{2}( \sum_{j=0}^{n-1}e^{it(n-1-2j)} +  \sum_{j=0}^{n-1}e^{-it(n-1-2j)}) =  \sum_{j=0}^{n-1}\frac{1}{2}(e^{it(n-1-2j)}+e^{-it(n-1-2j)})\]
So we have:
\begin{equation}
\frac{sin(nt)}{sin(t)} =  \sum_{j=0}^{n-1} cos((n-1-2j)t)
\end{equation}
Now we prove the first part by induction on n for n=1 it is trivial. so assume it is true for $n<k$ we will prove that cos(kt) has the desired property.
First notice that by equation 6.10 and our induction hypothesis: 
\[sin((k-1)t) = sin(t)p(cos(t))\]
Where p is a polynomial. Hence:
\[cos(kt) = cos(t)cos((k-1)t)-sin(t)sin(t)p(cos(t)) =  cos(t)cos((k-1)t)-p(cos(t)) +(cos(t))^2p(cos(t))\]
So using the induction hypothesis for cos((k-1)t) finishes the proof of the first part.
The second part follows from using the first part and equation 6.10.
\end{proof}
\begin{lemma}\label{poly-sinh}
cosh(nt) is a polynomial in terms of cosh(t) and 
$\frac{sinh(nt)}{sinh(t)}$ is a polynomial in terms of cosh(t).(as a result these are also polynomials in terms of -2cosh(t))
\end{lemma}
\begin{proof}
The proof is the same as lemma~\ref{poly-sin}.
\end{proof}
\begin{theorem}\label{well defined derivative}
The components of the master equations have a well-defined absolute value for the limit of their derivatives at -2 (t=0) regardless of whether we approach from the right or the left.
\end{theorem}
\begin{proof}
It follows from lemma~\ref{poly-sin} and lemma~\ref{poly-sinh} that the components are polynomials in terms of their respective change of variables hence using lemma~\ref{the two sides} our proof is complete.
\end{proof}

\begin{lemma}\label{zerolink}
Let p be a given polynomial and make the change of variables x=-2cosh(t) \\for $x \in (-\infty,-2)$. Assume p(-2)=0 and that the limit of the ith derivatives of p(-2cosh(t)) in terms of t are all zero at t=0 for all i.
 Then p=0.
\end{lemma}
\begin{proof} 
Using Theorem~\ref{bruno-formula} write:
\[
|(p(-2cosh(t)))^{(2n-)}(0)| = |\sum \frac{2n!}{k_2!k_4!...k_{2n}!}p^{(k_2+...k_{2n})}(-2)(\frac{-2}{2!})^{k_2}...(\frac{-2}{2i!})^{k_{2i}}...(\frac{-2}{2n!})^{k_{2n}}|
\]
Let r be the smallest value for which $p^{(r)}(-2)\neq0$; then:
\[
|(p(-2cosh(t)))^{(2r-)}(0)| =  |\frac{2r!}{r!}p^{(r)}(-2)(\frac{-2}{2!})^{r}|>0
\]
since the only way to partition 2r into r even parts is r parts of size 2.
This is a contradiction with the derivatives being zero (in terms of t); hence no such r exists and the proof is complete.
\end{proof}

\section{Analysis of the master equation}\label{sec:master}
Our aim is to identify the term in the master equation that determines the sign to compare the sign of $p_{2(n+1)+1}$ and $p_{m,k}$.\\
We rewrite the master equation in an appropriate form:
\begin{equation}
\frac{-sin((2n+1)t)}{sin(t)}(cos(t)(p_{1,1}+p_{0,0})+p_{1,0}+p_{0,1})+cos((2n+1)t)(p_{0,0}-p_{1,1})-c(-2cos(t))
\end{equation}
Put $cos(t)(p_{1,1}+p_{0,0})+p_{1,0}+p_{0,1} =q(-2cos(t))$ where q is the polynomial $\frac{-x}{2}(p_{1,1}+p_{0,0})+p_{1,0}+p_{0,1}$.
and $p_{0,0}-p_{1,1}=d$; The equation turns into(ignoring the c(x) term):
\begin{equation}
\frac{-sin((2n+1)t)}{sin(t)}q+cos((2n+1)t)d
\end{equation}
similarly we have:
\begin{equation}
\frac{-sinh((2n+1)t)}{sinh(t)}q+cosh((2n+1)t)d
\end{equation}
Finally we state the following simple inequality which will be used in order to compare the terms:
\begin{gather}|\frac{-sin((2n+1)t)}{sin(t)}q+cos((2n+1)t)d|\leq|\frac{q(-2cos(t))}{sin(t)}|+|d(-2cos(t))|\end{gather}
\begin{theorem}\label{eigen-exists}
For any $\epsilon>0$ and a given graph G, there is some C such that for $n>C$, $G_n$ has an eigenvalue in $(-2, -2+\epsilon)$.
\end{theorem}
\begin{proof}
Notice that $P_n$ is a subgraph of $G_n$. $G_n-P_n$ has $|V(G)|$ vertices which is independent of n.
On the other hand, from the properties of the path graph we know that the number of eigenvalues in $(-2, -2+\epsilon)$ tends to infinity as n increases.
So adding all this up and using the interlacing Theorem; when we have more than $|V(G)|$ eigenvalues of  $P_n$ in this range we get an eigenvalue of $G_n$ as well which finishes the proof.
\end{proof}
We begin by investigating the absolute values of the derivatives of our polynomials in terms of t(so q and d are considered as q(-2cos(t)) and d(-2cos(t)) or q(-2cosh(t)) and d(-2cosh(t)) whichever appropriate.) at t=0,permitted by Theorem~\ref{well defined derivative}:
\begin{lemma}\label{induct-first}
Recall lemma~\ref{recur-formula}, If for each N there exist $n>N$ and $\epsilon>0$ such that\\ $|xp_{n+1,n+1}-p_{n,n+1}-p_{n+1,n}|\leq|c(x)|$ on the interval $(-2-\epsilon,-2)$,\\
and $q^{(2i)}(0)=0$ for $0\leq 2i \leq2k$. Also for $0\leq 2i <2k$, $c^{(2i)}(0)=d^{(2i)}(0)=0$ 
and  $|d^{(2k)}(0)|=|c^{(2k)}(0)|$. Then  $|c^{(2(k+1))}(0)|=|d^{(2(k+1))}(0)|$,
 $d^{(2k)}(0)=0$ and $q^{(2(k+1))}(0)=0$.
\end{lemma}
\begin{proof}
The first condition means that $|\frac{-sinh((2n+1)t)}{sinh(t)}q+cosh((2n+1)t)d|\leq|c(-2cosh(t))|$ at $(0,\epsilon)$ for some epsilon.
From the conditions we see that most of the terms of 2(k+1)th derivative of equation 7.17 are zero at the limit besides three of them:
\[(2k+1)(k+1)cosh((2n+1)t)^{(2)}d^{(2k)}+cosh((2n+1)t)d^{(2(k+1))}+\frac{-sinh((2n+1)t)}{sinh(t)}q^{(2(k+1))}\]
The $q^{(2(k+1))}$ term is of order n at the limit and the $d^{(2(k+1))}$ term will have constant order in terms of n.
While the $d^{(2k)}$ term will be of order $n^2$. To see why the term of order $n^2$ must vanish, write $H$ for the
hyperbolic expression above and $a=d^{(2k)}(0)/(2k)!$. In $H^2-c^2$
the coefficient of $t^{4k}$ is zero by hypothesis, and the coefficient
of $t^{4k+2}$ is $(2n+1)^2a^2+O(n)$ by the displayed derivative.
Since $H^2-c^2\leq0$ near zero for arbitrarily large $n$, we must
have $a=0$ so $d^{(2k)}=0$. The term of order $n$ gives $q^{(2(k+1))}(0)=0$ with the same argument when we already know the $n^2$ term is zero.\\
So we have $c^{(2i)}(0)=d^{(2i)}(0)=0$ for $0\leq 2i \leq2k$ (the case for 2k can be deduced from $d^{(2k)}(0)=0$ which we discussed and the equality condition) 
Now given them being zero $|c^{(2(k+1))}(0)|<|d^{(2(k+1))}(0)|$ gives a similar contradiction with $|xp_{n+1,n+1}-p_{n,n+1}-p_{n+1,n}|\leq|c(x)|$.
Now suppose by way of contradiction $|c^{(2(k+1))}(0)|>|d^{(2(k+1))}(0)|$, hence $|c|>|d|$ in some neighborhood of -2 (justified by lemma~\ref{the two sides}). Looking at inequality 7.18 we have q goes to zero at t=0 from the conditions and because of the cosine in the change of variable, the Taylor series of q
 consists only of even terms at t=o hence q goes to zero with order $t^{2(k+2)}$ while sine goes to zero with order t hence the fraction $|\frac{q(-2cos(t))}{sin(t)}|$ goes to zero with order 2k+3 so knowing $|c|-|d|$ has positive leading term $t^{2(k+1)}$ in some neighborhood we can deduce that 
for all n large enough in a fixed neighborhood, $|xp_{n+1,n+1}-p_{n,n+1}-p_{n+1,n}|<|c(x)|$ (notice that the right side of the inequality 7.18 is independent of n) which means $p_{2(n+1)+1}\neq0$ in some fixed neighborhood of -2 for large enough n; this gives a contradiction with Theorem~\ref{eigen-exists} hence $|c^{(2(k+1))}(0)|=|d^{(2(k+1))}(0)|$.
\end{proof}
\begin{theorem}\label{sign-determine}
There exists C such that for all $n>C$, There exists $\epsilon>0$ such that for all x in $(-2-\epsilon, -2)$: $|xp_{n+1,n+1}-p_{n,n+1}-p_{n+1,n}|\geq|c(x)|$ and the sign of $p_{2(n+1)+1}$ is determined by $\frac{-sinh((2n+1)t)}{sinh(t)}q+cosh((2n+1)t)d$ at $(-2-\epsilon, -2)$.
\end{theorem}
\begin{proof}
We prove this by assuming the oppossite that is for each N there exist $n>N$ and $\epsilon>0$ such that\\ $|xp_{n+1,n+1}-p_{n,n+1}-p_{n+1,n}|\leq|c(x)|$ at $(-2-\epsilon,-2)$(this is the opposite of the statement since we are dealing with polynomials and they always have an strict inequality for small enough neighborhood), and using induction on the derivatives of equation 7.17. First the base case, notice that at -2 we have the limit of equation 7.17 that is:
 \[-(2n+1)q+d\]
Since the q term is of order n while c(-2) is a constant we must have q(-2)=0. That means $|c(-2)|\geq|d(-2)|$. Assuming $|c(-2)|>|d(-2)|$ and using inequality 7.18 since q(-2)=0 a similar analysis to what we had in the proof of 
lemma~\ref{induct-first} shows that $|xp_{n+1,n+1}-p_{n,n+1}-p_{n+1,n}|<|c(x)|$ for all n large enough, in a neighborhood of -2 which leads to a contradiction with Theorem~\ref{eigen-exists}; So $|c(-2)|=|d(-2)|$. These are exactly the base case needed to start applying lemma~\ref{induct-first} and that will give us the fact that q and all of its derivetives are 0 at t=0 in terms of t. On the other hand, by lemma~\ref{zerolink} applied to q(-2cosh(t)) we deduce that q is the zero function, but that is clearly not true since q is a polynomial of order $|V(G_{1,1})|+1$ and as such we arrive at a contradiction proving the theorem.
\end{proof}
\section{The sign change and proof of Conjectures}\label{sec:signchange}
We begin with the proof of Conjecture 2:
\begin{proof}
Adapting Theorem~\ref{thm:jacobi-minor} to the matrix $xI-A$ we get the equation:
\[p_{0,1}p_{1,0}-g^2=p_{1,1}p_{0,0}\]
Furthermore, according to Theorem~\ref{sign-criterion} to prove the conjecture it suffices to compare the signs.
Now using Theorem~\ref{sign-determine} we only need to compare the signs of the following polynomials for small $\epsilon$ in $(-2-\epsilon, -2)$ ($2h+3=n+m+2$):
\begin{equation}
\frac{-sinh((2h+1)t)}{sinh(t)}(\frac{-x}{2}(p_{1,1}+p_{0,0})+p_{1,0}+p_{0,1})+cosh((2h+1)t)(p_{0,0}-p_{1,1})
\end{equation}
\begin{gather}
p_{n+1,m+1} = (-1)^{m+n}(\frac{sinh((m+1)t)}{sinh(t)}\frac{sinh((n+1)t)}{sinh(t)}p_{1,1}+\frac{sinh((m+1)t)}{sinh(t)}\frac{sinh(nt)}{sinh(t)}p_{0,1}\notag\\+\frac{sinh(mt)}{sinh(t)}\frac{sinh((n+1)t)}{sinh(t)}p_{1,0}+\frac{sinh(mt)}{sinh(t)}\frac{sinh(nt)}{sinh(t)}p_{0,0})
\end{gather}
Let u be the least power of (x+2) that occurs within $p_{i,j}$ for $i,j \in \{0,1\}$ (the order of x+2 in the gcd). Put:\\
$(x+2)^uq_{i,j} = p_{i,j}$ for $i,j \in {0,1}$ and $(x+2)^ug'= g$\\
Then:
\begin{equation}q_{0,1}q_{1,0}-q_{1,1}q_{0,0}=g'^2
\end{equation}
so the equation remains valid in the new variables.(Also since $p_{0,1}p_{1,0}-p_{1,1}p_{0,0}=g^2$, $(x+2)^u | g$ so $g'$ is a polynomial.)\\
We can factor out $(x+2)^u$ from equations 8.19 and 8.20 and since the extra factor is the same in both of them it doesn't matter for the sign comparison so we can compare the signs of:
\begin{equation}
\frac{-sinh((2h+1)t)}{sinh(t)}(\frac{-x}{2}(q_{1,1}+q_{0,0})+q_{1,0}+q_{0,1})+cosh((2h+1)t)(q_{0,0}-q_{1,1})
\end{equation}
\begin{gather}
(-1)^{m+n}(\frac{sinh((m+1)t)}{sinh(t)}\frac{sinh((n+1)t)}{sinh(t)}q_{1,1}+\frac{sinh((m+1)t)}{sinh(t)}\frac{sinh(nt)}{sinh(t)}q_{0,1}\notag\\+\frac{sinh(mt)}{sinh(t)}\frac{sinh((n+1)t)}{sinh(t)}q_{1,0}+\frac{sinh(mt)}{sinh(t)}\frac{sinh(nt)}{sinh(t)}q_{0,0})
\end{gather}
We investigate the first case:
\[q_{1,1}(-2)+q_{0,0}(-2)+q_{1,0}(-2)+q_{0,1}(-2) \neq 0\]
Taking the limit as x goes to -2 from 8.22, we have:
\[-(2h+1)(q_{1,1}(-2)+q_{0,0}(-2)+q_{1,0}(-2)+q_{0,1}(-2))+(q_{0,0}(-2)-q_{1,1}(-2))\]
And taking the limit as x goes to -2 from 8.23:
\begin{gather}(-1)^{m+n}(mn(q_{1,1}(-2)+q_{0,0}(-2)+q_{1,0}(-2)+q_{0,1}(-2))\notag\\+n(q_{1,1}(-2)+q_{0,1}(-2))+m(q_{1,1}(-2)+q_{1,0}(-2))+q_{1,1}(-2))\end{gather}
Given the condition and the fact that with large m,n and h the first term will be larger than the rest, noticing that $2h+3=n+m+2$ both equations will have the same sign as $-(q_{1,1}(-2)+q_{0,0}(-2)+q_{1,0}(-2)+q_{0,1}(-2))$ and we can confirm the theorem in this case (having the same sign at -2 will guarantee the same sign in a small neighborhood of -2).
The second case is:
\[q_{1,1}(-2)+q_{0,0}(-2)+q_{1,0}(-2)+q_{0,1}(-2) = 0\]
and,
\[q_{0,0}(-2)-q_{1,1}(-2) \neq 0\]
For 8.22 we will have, $q_{0,0}(-2)-q_{1,1}(-2)$.
While 8.23 will become:
\[(-1)^{m+n}(n(q_{1,1}(-2)+q_{0,1}(-2))+m(q_{1,1}(-2)+q_{1,0}(-2))+q_{1,1}(-2))\]
So the important terms for large m and n in this case are $(q_{1,1}(-2)+q_{1,0}(-2))$ and $(q_{1,1}(-2)+q_{0,1}(-2))$.
Using $q_{1,1}(-2)+q_{0,0}(-2)+q_{1,0}(-2)+q_{0,1}(-2) = 0$:
\[(q_{1,1}(-2)+q_{1,0}(-2))+(q_{1,1}(-2)+q_{0,1}(-2)) = 2q_{1,1}(-2)-(q_{1,1}(-2)+q_{0,0}(-2)) = -(q_{0,0}(-2)-q_{1,1}(-2))\]
Also using equation 8.21:
\[(q_{1,1}(-2)+q_{1,0}(-2))(q_{1,1}(-2)+q_{0,1}(-2)) = (q_{1,1}(-2))^2+q_{1,1}(-2)(q_{0,1}(-2)+q_{1,0}(-2))+q_{0,1}(-2)q_{1,0}(-2)\]
\begin{gather} (q_{1,1}(-2))^2+q_{1,1}(-2)(q_{0,1}(-2)+q_{1,0}(-2))+q_{0,1}(-2)q_{1,0}(-2) = \notag \\( (q_{1,1}(-2))^2-q_{1,1}(-2)(q_{1,1}(-2)+q_{0,0}(-2))+q_{1,1}(-2)q_{0,0}(-2)+g'^2 = g'^2\end{gather}
Since the product is non negetive $(q_{1,1}(-2)+q_{1,0}(-2))$ and $(q_{1,1}(-2)+q_{0,1}(-2))$ have the same sign if they are nonzero. Also since their addition is nonzero only one of them can be zero and the nonzero one will have the same sign as $-(q_{0,0}(-2)-q_{1,1}(-2))$.
Putting these facts together with $(-1)^{m+n} = -1$ we get that both equations have the same sign as $q_{0,0}(-2)-q_{1,1}(-2)$ which proves the theorem in this case.
The third case is:
\[q_{1,1}(-2)+q_{0,0}(-2)+q_{1,0}(-2)+q_{0,1}(-2) = 0\]
and,
\[q_{0,0}(-2)-q_{1,1}(-2) = 0\]
Again since $(q_{1,1}(-2)+q_{1,0}(-2))$ and $(q_{1,1}(-2)+q_{0,1}(-2))$ have the same sign and from the conditions they add up to zero both of them are zero, hence:
\[q_{1,1}(-2) = -q_{1,0}(-2) = -q_{0,1}(-2) = q_{0,0}(-2)\]
These cannot be zero since we already factored out (x+2) from their gcd.
As a result of $(q_{1,1}(-2)+q_{1,0}(-2))$ and $(q_{1,1}(-2)+q_{0,1}(-2))$ being zero, the value of equation 8.23 becomes $(-1)^{m+n}q_{1,1}$ at -2.
So because $q_{1,1} \neq 0$ the sign is the same as $-q_{1,1}$.\\
Equation 8.22 goes to zero at -2 (t=0) so we need to investigate its second derivative (with respect to t). Using the conditions we can ignore some zero terms and write:
\begin{equation}
-(2h+1)(q_{1,1}+q_{0,0}+q_{1,0}+q_{0,1})^{(2)}(0) -(2h+1)(q_{1,1}(0)+q_{0,0}(0)) +(q_{0,0}-q_{1,1})^{(2)}(0)
\end{equation}
To deal with the term $(q_{1,1}(-2)+q_{0,0}(-2)+q_{1,0}(-2)+q_{0,1}(-2))^{(2)}$ first notice that\\ $g'^{2}(-2)=q_{0,1}(-2)q_{1,0}(-2)-q_{1,1}(-2)q_{0,0}(-2)=q_{1,1}^2-q_{1,1}^2=0$.
Taking the second derivative (with respect to t) from 8.21 we get:
\[
q_{0,1}^{(2)}(0)q_{1,0}(0)+q_{1,0}^{(2)}(0)q_{0,1}(0)-q_{1,1}^{(2)}(0)q_{0,0}(0)-q_{0,0}^{(2)}(0)q_{1,1}(0)=2g'^{(2)}(0)g'(0)
\]
Using $q_{1,1}(-2) = -q_{1,0}(-2) = -q_{0,1}(-2) = q_{0,0}(-2)$: 
\begin{equation}
q_{1,1}(0)(q_{1,1}+q_{0,0}+q_{1,0}+q_{0,1})^{(2)}(0) = 0
\end{equation}
This together with equation 8.26 shows that since $q_{1,1}(-2)$ and $q_{0,0}(-2)$ have the same sign and are nonzero (hence $(q_{1,1}(0)+q_{0,0}(0)) \neq 0$); The sign will be the same as  $-(q_{1,1}(0)+q_{0,0}(0))$ which has the same sign as $-q_{1,1}$. This finishes the final case.
\end{proof}
\begin{theorem}
If conjecture 2 is true, then conjecture 1 is true.
\end{theorem}
\begin{proof}
Using Theorem~\ref{thm:pendant-stabilization} we see that the stabilization occurs for pendants, now using conjecture 2 the stabilization carries over to the subdivisions finishing conjecture 1.
\end{proof}
So we have proven both conjectures as a result of the theorem above.




\end{document}